\documentclass[11pt]{article}

\usepackage[a4paper, margin=1in]{geometry}
\usepackage{setspace}

\usepackage{titlesec}
\titleformat*{\section}{\Large\bfseries\boldmath}
\titleformat*{\subsection}{\large\bfseries\boldmath}

\usepackage{amsmath, amssymb, amsthm, mathtools}

\usepackage[shortlabels]{enumitem}

\usepackage{graphicx}
\usepackage[dvipsnames]{xcolor}

\usepackage[
    setpagesize=false,
    colorlinks=true,
    linkcolor=BrickRed,
    citecolor=OliveGreen,
    urlcolor=black,
    pdfencoding=auto,
    psdextra,
]{hyperref}
\usepackage[capitalize]{cleveref}

\setlist[enumerate,1]{label=(\arabic*), ref=(\arabic*)}

\numberwithin{equation}{section}

\everydisplay\expandafter{\the\everydisplay
    \abovedisplayskip=10pt plus 3pt minus 1pt
    \belowdisplayskip=10pt plus 3pt minus 1pt
    \abovedisplayshortskip=0pt plus 3pt
    \belowdisplayshortskip=6.0pt plus 3pt minus 1pt
}
\titlespacing*{\section}{0pt}{3ex plus .6ex minus .2ex}{1.6ex plus .3ex minus .2ex}
\titlespacing*{\subsection}{0pt}{2.7ex plus .5ex minus .2ex}{1.2ex plus .25ex minus .15ex}

\theoremstyle{plain}
\newtheorem{theorem}{Theorem}[section]
\newtheorem{lemma}[theorem]{Lemma}
\newtheorem{corollary}[theorem]{Corollary}
\newtheorem{claim}[theorem]{Claim}

\theoremstyle{definition}
\newtheorem{example}[theorem]{Example}

\crefname{claim}{claim}{claims}

\newenvironment{claimproof}[1][Proof of claim]
  {\begin{proof}[#1]}
  {\end{proof}}

\newcommand{\NN}{\mathbb{N}}
\newcommand{\calA}{\mathcal{A}}
\newcommand{\calC}{\mathcal{C}}
\newcommand{\calH}{\mathcal{H}}
\newcommand{\calP}{\mathcal{P}}
\newcommand{\calW}{\mathcal{W}}

\newcommand{\ve}{\varepsilon}
\newcommand{\HH}{\mathbf{H}}
\newcommand{\bp}{\mathbf{p}}
\newcommand{\om}[1]{\Omega_{n,#1}}
\newcommand{\smallsign}[2]{\scalebox{0.75}{$#1#2$}}
\newcommand{\cplus}{c_{\mathpalette\smallsign{+}}}
\newcommand{\cminus}{c_{\mathpalette\smallsign{-}}}
\newcommand{\den}{\mu}    

\DeclareMathOperator{\E}{\mathbb{E}}    
\DeclareMathOperator{\Prob}{\mathbb{P}} 
\DeclareMathOperator{\Var}{Var}
\DeclareMathOperator{\Cov}{Cov}
\DeclareMathOperator{\Opt}{Opt}
\DeclareMathOperator{\Mono}{Mono}
\DeclareMathOperator{\ex}{ex}
\DeclareMathOperator{\Aut}{Aut}
\DeclareMathOperator{\MaxCut}{MaxCut}
\DeclarePairedDelimiter{\abs}{\lvert}{\rvert}

\title{Combinatorial transference theorems with sharp thresholds}

\date{}

\author{
Hyunwoo Lee%
        \thanks{Department of Mathematical Sciences, KAIST, South Korea and Extremal Combinatorics and Probability Group (ECOPRO), Institute for Basic Science (IBS).
        E-mail: {\ttfamily hyunwoo.lee@kaist.ac.kr}. Supported by the National Research Foundation of Korea (NRF) grant MSIT RS-2023-00210430, and the Institute for Basic Science (IBS-R029-C4).} \and
Joonkyung Lee%
        \thanks{School of Computational Sciences, KIAS, Seoul, South Korea. Email: \texttt{joonkyunglee@kias.re.kr}. Supported by the National Research Foundation of Korea (NRF) grant MSIT NRF-2022R1C1C1010300 and KIAS Individual Grant CG112101.} \and 
Jaehyeon Seo%
        \thanks{Department of Mathematics, Yonsei University, South Korea.
        Email: {\ttfamily jaehyeonseo@yonsei.ac.kr}.
        Supported by the National Research Foundation of Korea (NRF) grant MSIT NRF-2022R1C1C1010300.}
}

\usepackage[square,sort,comma,numbers]{natbib}
\begin{document}
\maketitle

\begin{abstract}
Combinatorial transference theorems, developed by Conlon and Gowers and independently by Schacht, deduce sparse random analogues of classical results in extremal combinatorics. While these theorems determine the order of magnitude of the thresholds, much less is known about whether these thresholds are sharp, especially if the corresponding extremal properties are not monotone.

We introduce a general criterion which ensures that a $1$-statement already implies a sharp threshold at the same scale. In particular, we obtain a sharp threshold version of Schacht's transference theorem under one additional balancedness assumption. As a consequence, we establish sharp thresholds for relative Tur\'an problems and homothetic configurations. We also apply this criterion to establish sharp thresholds for problems beyond the scope of Schacht's theorem, including Max-CSPs, Max $q$-Cut, and Ramsey multiplicity.
\end{abstract}


\section{Introduction}\label{sec:intro}

Threshold phenomena have been at the heart of random graph theory since its beginning.
In their seminal paper, Erd\H{o}s and R\'enyi~\cite{Erdos-Renyi} observed \emph{phase transitions} in many fundamental properties, meaning that a property that is almost never present soon becomes almost always present, in the theory of the Erd\H{o}s--R\'enyi random graphs $G(n,p)$.
Formally speaking, $G(n,p)$ denotes the graph on the vertex set $[n]=\{1,2,\dots,n\}$, where each edge appears independently with probability $p$. A \emph{graph property} is a family of graphs on the vertex set $[n]$ that is closed under isomorphism.
A function $p_0 = p_0(n)$ is a \emph{threshold} for a graph property $\calP$ if
\begin{equation*}
    \Prob(G(n,p) \in \calP) \longrightarrow
    \begin{cases}
        0 & \text{if } p = o(p_0), \\
        1 & \text{if } p = \omega(p_0),
    \end{cases}
\end{equation*}
where \(p=o(p_0)\) means \(p/p_0\to0\) and \(p=\omega(p_0)\) means \(p/p_0\to\infty\).
More generally, thresholds are defined in the same way for properties of a random subset of any finite set, obtained by including each element independently with probability $p$.
Here a \emph{property} of subsets of a finite set $\Omega$ is a family $\mathcal{A} \subseteq 2^{\Omega}$; it is \emph{nontrivial} if $\calA \neq \emptyset, 2^{\Omega}$, and \emph{monotone} if $A \in \calA$ and $A \subseteq B \subseteq \Omega$ imply $B \in \calA$.
A landmark result in the theory of thresholds was established in the 1980s by Bollob\'as and Thomason~\cite{Bollobas-Thomason}, who proved that every nontrivial monotone property of random subsets has a threshold.
Since then, determining the scale of the threshold of various combinatorial properties has been a central topic in both probabilistic combinatorics and statistical physics and has been extensively studied for decades, including a recent resolution of the (fractional) Kahn--Kalai conjecture~\cite{Kahn-Kalai,Talagrand,Frac-Kahn-Kalai,Park-Pham}.
See Perkins~\cite{perkins-survey} for a recent survey on threshold phenomena.


\paragraph{Sharp thresholds.}
Once the threshold function is known, perhaps the next natural question would be to determine whether the transition emerges in a `sharp' way. That is, is there a function $p_0 = p_0(n)$ such that, for every fixed $\varepsilon\in(0,1)$,
\begin{equation*}
    \Prob(G(n,p) \in \calP) \longrightarrow
    \begin{cases}
        0 & \text{if } p = (1-\varepsilon)p_0, \\
        1 & \text{if } p = (1+\varepsilon)p_0
    \end{cases}
\end{equation*}
holds? It turns out that not all the properties $\mathcal{P}$ admit a sharp threshold. For instance, it is not hard to check that a triangle subgraph emerges with a `coarse' threshold, meaning that the threshold function is \emph{not} sharp. In contrast, a classical example of a sharp threshold is the emergence of the giant component in $G(n,p)$.
Erd\H{o}s and R\'enyi~\cite{Erdos-Renyi} showed that for every fixed $0<\ve<1$, with high probability the largest component of $G(n,p)$ has order $O(\log n)$ when $p=(1-\ve)/n$ and order $\Theta(n)$ when $p=(1+\ve)/n$.
Thus, the property of the birth of a giant component has a sharp threshold at $1/n$.

In general, for a finite set $\Omega_n$ indexed by \(n\) and $p \in [0, 1]$, let $\Omega_{n, p}$ denote the random subset of $\Omega_n$ obtained by choosing each element independently at random with probability $p$.
We say that a sequence of properties $\calA_n \subseteq 2^{\Omega_n}$ has a \emph{sharp threshold at scale $p_0(n)$} if there exists a sequence $p_n^*=\Theta(p_0(n))$ such that for every fixed $0<\ve<1$,
\begin{equation*}
    \begin{cases}
        \mathbb{P}\big(\Omega_{n,(1-\ve)p_n^*} \in \calA_n\big) \longrightarrow 0,\\
        \mathbb{P}\big(\Omega_{n,(1+\ve)p_n^*} \in \calA_n\big) \longrightarrow 1.
    \end{cases}
\end{equation*}
A caveat here is that no convergence of $p_n^*/p_0(n)$ is assumed.
The reason is that, many sharp threshold theorems, including those in~\cite{FRRT,FHPS,FKSS} and in this paper, prove only that a suitable sequence $p_n^*$ exists.
We say that $(\calA_n)_{n \in \NN}$ satisfies the \emph{$1$-statement at scale $p_0(n)$} if there is a constant $\cplus > 0$ such that $\Prob(\Omega_{n, \cplus p_0} \in \calA_n) \to 1$, and the \emph{$0$-statement at scale $p_0(n)$} if there is a constant $\cminus > 0$ such that $\Prob(\Omega_{n, \cminus p_0} \in \calA_n) \to 0$.
Roughly speaking, the $0$- and $1$-statements locate the transition up to a constant factor,
whereas a sharp threshold locates it up to a factor of $1 \pm \ve$.

A fundamental result of Friedgut~\cite{Friedgut} provides a powerful sharp threshold criterion to determine which structural assumption of the monotone property distinguishes a sharp threshold from a coarse one.
Roughly speaking, if a monotone graph property has a coarse threshold, then it is `close' to a local property, namely that of containing a copy of some graph from a finite list of graphs of bounded size.
Thus, to establish a sharp threshold, it suffices to rule out such local approximations near the threshold.
Bourgain~\cite[Appendix]{Friedgut} obtained a related criterion for monotone properties of random subsets that requires no symmetry assumption.
Applications of these criteria include sharp thresholds for list coloring of complete bipartite graphs~\cite{Krivelevich-Nachmias} and for Ramsey properties~\cite{FRRT,FHPS,FKSS}.

The standard approach to proving sharp thresholds via the results of Friedgut and Bourgain relies on monotonicity through the Russo--Margulis formula.
To overcome this restriction, Lifshitz~\cite{Lifshitz} introduced the notion of \emph{almost monotonicity} and proved sharp threshold theorems for almost monotone Boolean functions.
Subsequently, Keevash, Lifshitz, Long, and Minzer~\cite[Corollary~8.3]{KLLM} obtained a sharp threshold criterion for almost monotone properties in terms of the generalized influences of small sets of coordinates.

Another approach to establishing sharp thresholds for non-monotone properties is to analyze the underlying extremal problem directly.
A notable example concerns the structure of the largest $H$-free subgraphs of $G(n,p)$.
Building on the work of DeMarco and Kahn~\cite{DeMarco-Kahn,DeMarco-Kahn-Turan}, Hoshen and Samotij~\cite{Hoshen-Samotij} and Hoshen, Samotij, and Zhukovskii~\cite{HSZ} determined a sharp threshold for the property that every largest $H$-free subgraph of $G(n,p)$ is $(\chi(H)-1)$-partite.
Their result holds for every nonbipartite, edge-critical, strictly $2$-balanced graph $H$.
A key ingredient in their proofs is a detailed analysis of maximum cuts in $G(n,p)$.

In this paper, we establish a sharp threshold criterion for a broad class of non-monotone properties arising from extremal combinatorics. Roughly speaking, our criterion shows that, under two mild assumptions, a \(1\)-statement already implies a sharp threshold at the same scale. Perhaps surprisingly, we obtain this criterion by a simple second moment argument.

One of our main motivations comes from combinatorial transference theorems, developed by Conlon and Gowers~\cite{Conlon-Gowers} and independently by Schacht~\cite{Schacht}. We show that, under one additional balancedness assumption, Schacht's transference theorem can be strengthened to yield sharp thresholds.


\paragraph{Combinatorial transference theorems.} One particularly interesting class of threshold problems arises from the study of random analogues of classical results in extremal combinatorics.
For instance, Mantel's theorem~\cite{Mantel} states that every triangle-free $n$-vertex graph contains at most $\lfloor n^2/4 \rfloor = (1/2+o(1))\binom{n}{2}$ edges.
A natural question is how sparse a random graph can be while still inheriting this extremal property.
To make this precise, for a graph $G$, let $\ex(G, K_3)$ denote the maximum number of edges in a triangle-free subgraph of $G$, so that Mantel's theorem reads $\ex(K_n, K_3) = (1/2 + o(1))\, e(K_n)$.
For a fixed $0<\ve<1/2$, we say that a graph $G$ has the \emph{relative Mantel property} if
\begin{equation}\label{eq:rel-mantel}
    \ex(G, K_3) < \biggl(\frac{1}{2} + \ve\biggr) e(G),
\end{equation}
that is, every triangle-free subgraph of $G$ contains fewer than a $(1/2+\ve)$-fraction of the edges of $G$.
This question of determining the threshold of the relative Mantel property was first studied in 1986 by Frankl and R\"odl~\cite{Frankl-Rodl}, who showed that for every fixed $\delta > 0$, \(G(n,p)\) has the relative Mantel property with high probability whenever $p \geq n^{-1/2+\delta}$.
Subsequently, Haxell, Kohayakawa, and {\L}uczak~\cite{HKL-even,HKL-odd} determined the threshold of the analogous property for every cycle in place of the triangle, and in particular showed that the threshold for the relative Mantel property is of order $n^{-1/2}$.
They also proposed a general conjecture concerning the random analogue of the Erd\H{o}s--Stone--Simonovits theorem. Later, Kohayakawa, {\L}uczak, and R\"odl~\cite{Kohayakawa-Luczak-Rodl-Turan} formulated this conjecture in terms of the maximum $2$-density and verified it for $K_4$.

Similar questions have also been extensively studied in additive combinatorics.
Classical theorems of Roth~\cite{Roth} ($k = 3$) and Szemer\'edi~\cite{Szemeredi} ($k \geq 4$) state that for every integer $k \geq 3$ and every $\delta > 0$, if $n$ is sufficiently large, then every subset of $[n]$ of size at least $\delta n$ contains a $k$-term arithmetic progression.
For $p = p(n) \in [0,1]$, let $[n]_p$ denote the random subset of $[n]$ obtained by including each integer independently with probability $p$.
Kohayakawa, {\L}uczak, and R\"odl~\cite{Kohayakawa-Luczak-Rodl-AP} established a random analogue of Roth's theorem: for every $\delta > 0$, there exists a constant $C > 0$ such that if $p \geq Cn^{-1/2}$, then with high probability the random set $A = [n]_p$ has the property that every subset of $A$ of size at least $\delta\abs{A}$ contains a three-term arithmetic progression.
For longer arithmetic progressions, much less was known.

Both problems remained open until the breakthrough of Conlon and Gowers~\cite{Conlon-Gowers} and, independently, Schacht~\cite{Schacht}.
They developed general \emph{combinatorial transference theorems}, which transfer a wide range of classical results in extremal combinatorics to sparse random settings at the optimal scale of~$p$.
In the terminology above, they establish the $1$-statement at this scale; for density results such as these, the matching $0$-statement follows from a simple deletion argument.
In particular, their results establish the random analogues of the Erd\H{o}s--Stone--Simonovits theorem and Szemer\'edi's theorem discussed above.
A stability version of the general transference theorem of Schacht~\cite[Theorem~3.3]{Schacht} was subsequently established by Samotij~\cite{Samotij}.

A couple of years later, an alternative approach to these problems was  developed by Balogh, Morris, and Samotij~\cite{Balogh-Morris-Samotij} and Saxton and Thomason~\cite{Saxton-Thomason}, now known as the hypergraph container method, which also resolves the K{\L}R conjecture of Kohayakawa, {\L}uczak, and R\"odl~\cite{Kohayakawa-Luczak-Rodl-Turan}. See also~\cite{CGSS,Nenadov-KLR,Nenadov-Containers}.
Fairly recently, Allen, B\"ottcher, Lada, and Mergoni Cecchelli~\cite{ABLM} developed a more general transference principle, building on the approach of Conlon and Gowers, that allows one to transfer counting estimates of combinatorial objects to sparse random settings. See also~\cite{Nenadov-Dense} for an alternative proof inspired by the hypergraph container method.

These results determine the order of the thresholds for the density properties discussed above, leaving open whether these thresholds are sharp.
A major obstacle to proving sharpness is that these density properties need not be monotone.


\subsection{Our results}
To formulate our sharp threshold criterion, we introduce the notion of an \emph{optimization system}.
Roughly speaking, we consider a combinatorial optimization problem on a random collection of objects and ask whether the optimum is less than a fixed fraction of the number of objects present.
For instance, in the relative Mantel problem~\eqref{eq:rel-mantel}, the objects are the edges of $G(n,p)$ and the optimum is the maximum number of edges in a triangle-free subgraph.
In this case, our criterion yields a sharp threshold at scale $n^{-1/2}$.

Our main result (\Cref{thm:opt}) gives two conditions on an optimization system under which a $1$-statement at scale $p_0(n) \to 0$ implies a sharp threshold at the same scale.
The first concerns the concentration of the number of objects present around its mean.
The second bounds the average \emph{isolation cost} of an object, which we introduce in \Cref{subsec:opt-system}.

In Schacht's transference theorem~\cite[Theorem~3.3]{Schacht}, the objects are the vertices of a random induced subhypergraph of a uniform hypergraph, and the optimum is its independence number.
Schacht's theorem supplies the $1$-statement, and we show that one additional assumption, which we call \emph{$\bp$-balancedness}, guarantees both conditions of our criterion.
This yields our sharp threshold version of Schacht's transference theorem (\Cref{thm:schacht+sharp}).

Our general criterion also applies to problems beyond the scope of Schacht's theorem, as the last two applications below illustrate.
In both cases, we apply \Cref{thm:opt} directly.
The first two applications follow from \Cref{thm:schacht+sharp}.
We state and prove both theorems in \Cref{sec:main} and discuss the four applications in detail in \Cref{sec:applications}.

\begin{enumerate}
    \item \textbf{Tur\'an problems.}
    Let \(F\) be a balanced $r$-uniform hypergraph with two intersecting edges and $\delta\in (0, 1 - \pi(F))$.
    Then the property that every $F$-free subhypergraph of $G^{(r)}(n,p)$ has less than a $(\pi(F) + \delta)$-fraction of its edges has a sharp threshold at scale $n^{-1/m_r(F)}$.
    Here \(\pi(F)\) is the Tur\'{a}n density of \(F\) and $m_r(F)$ is the maximum $r$-density of \(F\).

    \item \textbf{Homothetic configurations.}
    Let \(\delta\in(0,1)\) be a real, \(k\ge3\) be an integer, and \(F\subseteq\NN^r\) be of size \(k\).
    Then the property that every subset of the $p$-random subset of $[n]^r$ of relative density at least $\delta$ contains a homothetic copy of $F$ has a sharp threshold at scale $n^{-1/(k-1)}$. In particular, this gives sharp thresholds for the random analogues of Szemer\'edi's theorem and the corners theorem.

    \item \textbf{Max-CSPs and Max $q$-Cut.} For a positive integer $k$ and a general class of random constraint satisfaction problems of arity $k$, concerning the maximum proportion of constraints that can be simultaneously satisfied, we establish a sharp threshold at scale $n^{1-k}$. As a special case, for every integer $q \geq 2$ and every $0 < t < 1/q$, the property that the max $q$-cut of $G(n,p)$ contains fewer than a $(1-t)$-fraction of its edges has a sharp threshold at scale $n^{-1}$.

    \item \textbf{Ramsey multiplicity.} Let $H$ be an arbitrary balanced graph with $m_2(H) > 1$ and $\ell \geq 2$ be an integer. Then for every positive $t$ below the $\ell$-color Ramsey multiplicity constant of $H$, the property that for every $\ell$-edge-coloring of $G(n,p)$, the number of monochromatic $H$-copies is more than a $t$-fraction of the total number of $H$-copies in the underlying graph has a sharp threshold at scale $n^{-1/m_2(H)}$.
\end{enumerate}


\section{Preliminaries}\label{sec:prelim}

For a positive integer $n$, write $[n] \coloneqq \{1,2, \dots, n\}$ and $(n)_r \coloneqq n(n - 1)\dotsm(n - r + 1)$ for a positive integer $r \leq n$. For a real $p\in [0, 1]$ and a finite set $\Omega$, let $\Omega_p$ be its \(p\)-random subset, which is the random subset of $\Omega$ obtained by choosing each element independently at random with probability $p$. This process of obtaining \(\Omega_p\) from \(\Omega\) is called \emph{\(p\)-thinning}. We consider a coupling $\Omega_p$ and $\Omega_q$ for a given $0 < p < q \leq 1$ by \((p/q)\)-thinning the sampled $\Omega_q$ to obtain \(\Omega_p\).
For a sequence of finite sets $(\Omega_n)_{n\in \NN}$, write $\om{p} \coloneqq (\Omega_n)_p$.
A function $f \colon 2^{\Omega} \to \mathbb{R}$ is \emph{increasing} if $f(A) \leq f(B)$ whenever $A \subseteq B \subseteq \Omega$, and \emph{monotone} if $f$ or $-f$ is increasing.
We say an inequality holds uniformly for $p = \Theta(p_0)$ if it holds uniformly in every fixed window $c_1p_0 \leq p \leq c_2p_0$, where $0 < c_1 < c_2 < \infty$. The inequality itself may depend on $c_1$ and $c_2$.

A \emph{$k$-uniform hypergraph} $\calH = (V, E)$ consists of a finite vertex set $V$ and a set $E \subseteq \binom{V}{k}$; in particular, all hypergraphs are simple, and graphs are $2$-uniform hypergraphs.
For $X \subseteq V$, let $\calH[X]$ be the subhypergraph of $\calH$ induced by $X$. We write $e(\calH)$ for the number of edges of $\calH$. A set $I \subseteq V$ is \emph{independent} in $\calH$ if it contains no edge of $\calH$, and the \emph{independence number} $\alpha(\calH)$ is the maximum size of an independent set in $\calH$.

\subsection{Schacht's transference theorem}\label{subsec:schacht}
Schacht's transference theorem gives a $1$-statement for properties of the following form: every sufficiently large subset of a random vertex subset contains an edge of a given hypergraph. It requires two assumptions on the hypergraphs, a supersaturation condition and a bound on the second moments of degrees in random vertex subsets.

Fix an integer $k \geq 2$. Let $\HH = (\calH_n = (V_n, E_n))_{n \in \NN}$ be a sequence of $k$-uniform hypergraphs and $\bp = (p_0(n))_{n \in \NN}$ a sequence of probabilities. We write $p_0$ for $p_0(n)$ when $n$ is clear from the context.
For $a \geq 0$ and $X \subseteq V_n$, we write $X \to_a \calH_n$ if $\alpha(\calH_n[X]) < a \abs{X}$. Equivalently, every $W \subseteq X$ with $\abs{W} \geq a\abs{X}$ contains an edge of $\calH_n$. Note that $\emptyset \not\to_a \calH_n$.

The first assumption is a supersaturation condition. For a real $\den \geq 0$, we say that $\HH$ is \emph{$\den$-dense}\footnote{We write $\den$ in place of Schacht's $\alpha$ to avoid confusion with the independence number $\alpha(\calH)$.} if for every $\delta > 0$ there exist $\zeta > 0$ and $n_0$ such that the following holds. For every $n \geq n_0$ and $U\subseteq V_n$, we have
\begin{equation*}
    \abs{U} \geq (\den + \delta)\abs{V_n}
    \implies e(\calH_n[U]) \geq \zeta\abs{E_n}.
\end{equation*}
In other words, a set whose density exceeds $\den$ by a fixed amount contains a positive proportion of all the edges of $\calH_n$.

The second assumption controls how the edges are distributed in random vertex subsets.
For a $k$-uniform hypergraph $\calH = (V, E)$, $i \in [k - 1]$, $v \in V$, and $U \subseteq V$, let $\deg_i(v, U)$ be the number of edges of $\calH$ that contain $v$ and have at least $i$ vertices of the set $U \setminus \{v\}$.
Note that $\deg_i(v, U)$ is not the usual degree of a set of $i$ vertices; for instance, $\deg_i(v, V)$ is always the degree of $v$.
For $K \geq 1$, we say that $\HH$ is \emph{$(K, \bp)$-bounded} if for all sufficiently large $n$, $i \in [k - 1]$, and $q \in [p_0, 1]$,
\begin{equation*}
    \E\Biggl[\,\sum_{v \in V_n}\deg_i(v, V_{n, q})^2\Biggr] \leq Kq^{2i}\frac{\abs{E_n}^2}{\abs{V_n}}.
\end{equation*}
We can now state the theorem.

\begin{theorem}[Schacht~{\cite[Theorem~3.3]{Schacht}}]\label{thm:pre-sch}
Let $\bp = (p_0(n))_{n \in \NN}$ with $p_0 \to 0$ and $p_0^k\abs{E_n} \to \infty$. Suppose that $\HH = (\calH_n = (V_n, E_n))_{n \in \NN}$ is $\den$-dense and $(K, \bp)$-bounded for some $\den \geq 0$ and $K \geq 1$. Then for every $a \in (\den, 1)$, there is a constant $C \geq 1$ such that
\begin{equation*}
    \Prob(V_{n, Cp_0} \to_a \calH_n) \to 1.
\end{equation*}
\end{theorem}

Schacht states this theorem in a slightly different form; the version above follows by taking $\delta = a - \den$ in~\cite[Theorem~3.3]{Schacht} and choosing $\omega_n \to \infty$ so slowly that $\omega_n p_0 \to 0$, so that $Cp_0 \leq 1/\omega_n$ for all sufficiently large $n$.

As mentioned in \Cref{sec:intro}, we upgrade \Cref{thm:pre-sch} to a sharp threshold under an additional assumption, which we call $\bp$-balancedness.
We say that $\HH$ is \emph{$\bp$-balanced} if
\begin{equation}\label{eq:balance}
    p_0\abs{V_n} \to \infty,\qquad p_0^{k - 1}\abs{E_n} = \Theta(\abs{V_n}).
\end{equation}
The second condition gives $p_0^k\abs{E_n} = \Theta(p_0\abs{V_n})$, so the expected numbers of vertices and edges in $\calH_n[V_{n, p_0}]$ have the same order and tend to infinity. Many of the hypergraph sequences to which \Cref{thm:pre-sch} applies are also $\bp$-balanced; see \Cref{sec:applications}.


\subsection{Optimization systems}\label{subsec:opt-system}

All the properties that we consider in this paper have a common form.
We take a random subset of a ground set, solve a combinatorial optimization problem on the objects contained in this random subset, and ask whether the optimum is less than a fixed fraction of the number of these objects.
For instance, the relative Mantel property~\eqref{eq:rel-mantel} compares $\ex(G, K_3)$ with $e(G)$, and \Cref{thm:pre-sch} compares $\alpha(\calH_n[X])$ with $\abs{X}$.
We encode such a problem by three ingredients: a ground set $\Omega_n$ whose elements are sampled independently, a family $\calC_n$ of objects that we wish to count, and a family $\calW_n$ of feasible collections of objects, which describes the constraints of the optimization problem.
Each object consists of $s$ elements of the ground set, so that $s$ elements must be retained for a single object to appear.
Throughout the paper, we use the relative Mantel property as a running example.

Let $s$ be a positive integer. An \emph{optimization system of complexity $s$} is a sequence of triples $((\Omega_n, \calC_n, \calW_n))_{n\in \NN}$, where for each $n \in \NN$, $\Omega_n$ is a finite set, $\calC_n \subseteq \binom{\Omega_n}{s}$, and $\calW_n \subseteq 2^{\calC_n}$ is a nonempty hereditary family that contains every singleton $\{C\}$ with $C \in \calC_n$. Here a family is \emph{hereditary} if it is closed under taking subsets.
We call the members of $\calC_n$ \emph{objects} and the members of $\calW_n$ \emph{feasible}.

For $A \subseteq \Omega_n$, let $\calC_n(A) \coloneqq \{C \in \calC_n : C \subseteq A\}$ be the set of objects contained in $A$ and
\begin{equation*}
    \Opt_n(A) \coloneqq \max\{\abs{F}:F \subseteq \calC_n(A),\ F\in \calW_n\}.
\end{equation*}
For $a \in (0, 1)$, let
\begin{equation}\label{eq:Phi-calA-def}
    \Phi_a(A) \coloneqq \Opt_n(A) - a\abs{\calC_n(A)},
    \qquad
    \calA_n \coloneqq \{A \subseteq \Omega_n : \Phi_a(A) < 0\},
\end{equation}
that is, \(\calA_n\) is the property that every feasible collection of objects contained in $A$ has fewer than $a\abs{\calC_n(A)}$ members.

Since $\calW_n$ is hereditary, feasibility survives thinning: if $F \subseteq \calC_n(A)$ is feasible and $A' \subseteq A$, then $F \cap \calC_n(A')$ is feasible.
This is the only form of monotonicity that we use; in particular, $\Opt_n$ is increasing, whereas $\Phi_a$ and $\calA_n$ need not be monotone.

In most of our applications, we have $s = 1$ and $\calC_n = \{\{x\} : x \in \Omega_n\}$. In this case, we identify each singleton $\{x\}$ with $x$, so that $\calC_n(A) = A$ and the members of $\calW_n$ are subsets of $\Omega_n$. Larger complexity arises naturally when the objects that we count are copies of a fixed structure, each consisting of several elements of the ground set. For instance, for Ramsey multiplicity (\Cref{subsec:ramsey}), we take $\Omega_n = E(K_n)$ and the edge sets of copies of a graph $H$ in $K_n$ as objects, so the complexity is $e(H)$.

\begin{example}[Relative Mantel property]\label{ex:mantel}
Take $\Omega_n = \calC_n = E(K_n)$ and let $\calW_n$ be the family of all triangle-free edge sets in $K_n$, which gives an optimization system of complexity $1$.
Equivalently, $\calW_n$ is the family of independent sets of the $3$-uniform hypergraph on $E(K_n)$ whose edges are the edge sets of triangles in $K_n$; this is the hypergraph to which \Cref{thm:pre-sch} is applied for this property.
For every graph $G$ on $[n]$, we have
\begin{equation*}
    \abs{\calC_n(E(G))} = e(G),\qquad \Opt_n(E(G)) = \ex(G, K_3).
\end{equation*}
Taking $a = 1/2 + \ve$, the property $\calA_n$ consists precisely of the edge sets of graphs with the relative Mantel property~\eqref{eq:rel-mantel}.
Note that the objects are single edges rather than triangles: we count edges, and triangles enter only through the constraint $\calW_n$.
\end{example}

We now introduce the quantity that drives our sharp threshold criterion.
We say that an object $C$ is \emph{free} in a set $B \subseteq \Omega_n$ if $C \subseteq B$ and $F \cup \{C\} \in \calW_n$ for every feasible $F \subseteq \calC_n(B)$, that is, $C$ can be added to every feasible collection of objects contained in $B$.
For $A \subseteq \Omega_n$ and $C \in \calC_n(A)$, the \emph{isolation cost} of $C$ in $A$ is
\begin{equation*}
    I_A(C) \coloneqq \min\{\abs{T} : T \subseteq A \setminus C,\ C \text{ is free in } A \setminus T\},
\end{equation*}
the minimum number of elements of $A$ outside $C$ that must be deleted to make $C$ free.
The minimum is well defined, since $C$ is free in $C$ itself: $\calC_n(C) = \{C\}$ and $\{C\}$ is feasible.
When $s = 1$, we write $I_A(x)$ for $I_A(\{x\})$.

The role of the isolation cost is as follows.
Suppose that we thin $A$ with probability $\rho$.
Conditional on an object $C \in \calC_n(A)$ surviving, all elements of a fixed set $T$ attaining $I_A(C)$ are deleted with probability $(1 - \rho)^{I_A(C)}$.
In this event, $C$ is free in the thinned set.
Thus, if the isolation costs are bounded on average, we expect a positive proportion of the surviving objects to be free.
This observation underlies our sharp threshold criterion.

In \Cref{ex:mantel}, let $G$ be a graph on $[n]$ and $uv \in E(G)$.
The edge $uv$ is free in an edge set $B \ni uv$ if and only if no triangle in $B$ contains $uv$.
Indeed, if a triangle $uvw$ lies in $B$, then $F = \{uw, vw\}$ is feasible but $F \cup \{uv\}$ is not; otherwise, adding $uv$ to a triangle-free subset of $B$ creates no triangle.
In other words, $uv$ is free in $B$ if and only if it is an isolated vertex of the subhypergraph induced on $B$ by the triangle hypergraph in \Cref{ex:mantel}, which explains the name isolation cost.
Hence $I_{E(G)}(uv)$ is the minimum number of edges of $G$ other than $uv$ whose deletion destroys every triangle containing $uv$.
Since these triangles pairwise share only the edge $uv$, this is the number $\abs{N_G(u) \cap N_G(v)}$ of triangles in $G$ containing $uv$.
Consequently,
\begin{equation*}
    \E\big[I_{\om{p}}(uv) \mid uv \in \om{p}\big] = (n - 2)p^2,
\end{equation*}
which is $\Theta(1)$ precisely when $p = \Theta(n^{-1/2})$, the scale of the threshold for the relative Mantel property.
We return to this computation after \Cref{thm:opt}.


\section{A sharp threshold criterion}\label{sec:main}
In this section, we state and prove our sharp threshold criteria.
Our main result shows that, under two conditions on an optimization system, a $1$-statement for $\calA_n$ already implies a sharp threshold at the same scale.

\begin{theorem}\label{thm:opt}
    Let $((\Omega_n, \calC_n, \calW_n))_{n \in \NN}$ be an optimization system of complexity $s$. Let \(a\in(0,1)\) and define \(\Phi_a\) and \(\calA_n\) as in \eqref{eq:Phi-calA-def}. Let $\bp = (p_0(n))_{n \in \NN}$ be a sequence of probabilities such that $p_0 \to 0$. Suppose that, uniformly for $p = \Theta(p_0)$,
    \begin{equation}\label{eq:bounds}
        \Var\,\abs{\calC_n(\om{p})} = o(p^{2s}\abs{\calC_n}^2),\qquad
        \E\Biggl[\,\sum_{C \in \calC_n(\om{p})} I_{\om{p}}(C)\Biggr] = O(p^s\abs{\calC_n}).
    \end{equation}
    If there is a constant $\cplus > 0$ such that $\Prob(\om{\cplus p_0} \in \calA_n) \to 1$, then $\calA_n$ has a sharp threshold at scale $p_0$.
\end{theorem}

Both conditions in~\eqref{eq:bounds} are measured relative to the expected number $\E\,\abs{\calC_n(\om{p})} = p^s\abs{\calC_n}$ of objects in $\om{p}$: the first states that $\abs{\calC_n(\om{p})}$ is concentrated around its mean, and the second states that an object in $\om{p}$ has isolation cost $O(1)$ on average.
In fact, the proof shows that we may choose the threshold $p_n^* = \Theta(p_0)$ so that $\Prob(\om{p_n^*} \in \calA_n) = 1/2$ for all sufficiently large $n$.
In the case of the relative Mantel property (\Cref{ex:mantel}), take $\bp = (p_0(n))_{n \in \NN}$ with $p_0(n) = n^{-1/2}$ and let $p = \Theta(p_0)$.
By the computation in \Cref{subsec:opt-system}, we have
\begin{equation*}
    \E\Biggl[\,\sum_{uv \in \om{p}} I_{\om{p}}(uv)\Biggr]
    = p\binom{n}{2}\cdot(n - 2)p^2 = O\biggl(p\binom{n}{2}\biggr),
\end{equation*}
which verifies the second condition in~\eqref{eq:bounds}. The first follows from
\begin{equation*}
    \Var e(G(n, p)) = p(1 - p)\binom{n}{2}
    = o\biggl(p^2\binom{n}{2}^{\!2}\,\biggr).
\end{equation*}
Together with the known $1$-statement (see \Cref{sec:intro}), \Cref{thm:opt} implies that the relative Mantel property has a sharp threshold at scale $n^{-1/2}$.


\subsection{Proof of the main theorem}\label{subsec:proof}

To prove \Cref{thm:opt}, we first find a value $p_n^* = \Theta(p_0)$ at which $\calA_n$ has probability $1/2$, and then show that the transition around $p_n^*$ is sharp.
Our proof relies on two estimates.
First, in \Cref{lem:var}, we use Harris's inequality to show that the first condition in~\eqref{eq:bounds} implies concentration of $\Phi_a(\om{p})$ around its expectation.
The key observation behind the second estimate is that an object outside a largest feasible collection may survive thinning and become free.
We can therefore add all such objects to the surviving part of the collection while preserving feasibility.
In \Cref{lem:gain}, we use the second condition in~\eqref{eq:bounds} to quantify the resulting gain in expectation.
Combining these two estimates yields the desired sharp threshold.

We first bound the variance of $\Phi_a(\om{p})$ to establish concentration. For the relative Mantel property, we have $\Phi_a(E(G)) = \ex(G, K_3) - a e(G)$, which is not monotone, so Harris's inequality does not apply to it directly. However, adding an edge to $G$ either does not change $\ex(G, K_3)$ or increases it by one, so both $\ex(G, K_3)$ and $e(G) - \ex(G, K_3)$ are increasing in $E(G)$. This allows us to apply Harris's inequality to $e(G) \pm \Phi_a(E(G))$ instead.
The same argument works in the general setting.

\begin{lemma}\label{lem:var}
    For every $p \in (0, 1)$, we have
    \begin{equation*}
        \Var(\Phi_a(\om{p})) \leq \Var\,\abs{\calC_n(\om{p})}.
    \end{equation*}
\end{lemma}

\begin{proof}[Proof of \Cref{lem:var}]
For every pair of subsets $A \subseteq B \subseteq \Omega_n$, we have $\calC_n(A) \subseteq \calC_n(B)$, so every $F \in \calW_n$ contained in $\calC_n(A)$ is also contained in $\calC_n(B)$. This gives $\Opt_n(A) \leq \Opt_n(B)$.
For the upper bound, choose a feasible collection $F \subseteq \calC_n(B)$ with $\abs{F} = \Opt_n(B)$. Since $\calW_n$ is hereditary, $F \cap \calC_n(A) \in \calW_n$, so
\begin{align*}
    \Opt_n(A) &\geq \abs{F \cap \calC_n(A)} = \abs{F} - \abs{F \setminus \calC_n(A)} \\
    &\geq \Opt_n(B) - \abs{\calC_n(B) \setminus \calC_n(A)} \\
    &= \Opt_n(B) - (\abs{\calC_n(B)} - \abs{\calC_n(A)}).
\end{align*}
Combining these inequalities, we obtain
\begin{equation*}
    0 \leq \Opt_n(B) - \Opt_n(A) \leq \abs{\calC_n(B)} - \abs{\calC_n(A)},
\end{equation*}
whence both $\Opt_n(A)$ and $\abs{\calC_n(A)} - \Opt_n(A)$ are increasing in $A$. Since $0 < a < 1$, so are
\begin{align*}
    \abs{\calC_n(A)} + \Phi_a(A) &= \Opt_n(A) + (1 - a)\abs{\calC_n(A)}, \\
    \abs{\calC_n(A)} - \Phi_a(A) &= (\abs{\calC_n(A)} - \Opt_n(A)) + a\abs{\calC_n(A)}.
\end{align*}
Applying Harris's inequality~\cite{Harris}, which states that two increasing functions of $\om{p}$ are positively correlated, to these two functions gives
\begin{align*}
    0 &\leq \Cov\big(\abs{\calC_n(\om{p})} + \Phi_a(\om{p}),\, \abs{\calC_n(\om{p})} - \Phi_a(\om{p})\big) \\
    &= \Var\,\abs{\calC_n(\om{p})} - \Var(\Phi_a(\om{p})).
    \qedhere
\end{align*}
\end{proof}

We next compare the expectations of $\Phi_a$ before and after thinning.
The following lemma quantifies the expected gain from adding free objects to the surviving part of a feasible collection $F$.
In~\eqref{eq:gain-hypotheses}, the first hypothesis ensures that, in expectation, many objects lie outside $F$, while the second bounds the expected total isolation cost of all objects.
Together, these hypotheses allow us to control the average isolation cost of the objects outside $F$.

\begin{lemma}\label{lem:gain}
Let $0 < p < q \leq 1$ and $\rho = p/q$.
For each $A \subseteq \Omega_n$, fix a feasible collection $F_A \subseteq \calC_n(A)$ and write $F = F_{\om{q}}$.
Suppose that for some $\eta > 0$ and $B \geq 1$, we have
\begin{equation}\label{eq:gain-hypotheses}
    \E\,\abs{\calC_n(\om{q}) \setminus F} \geq \eta q^s\abs{\calC_n},
    \qquad
    \E\Biggl[\,\sum_{C \in \calC_n(\om{q})} I_{\om{q}}(C)\Biggr] \leq Bq^s\abs{\calC_n}.
\end{equation}
Then
\begin{equation}\label{eq:gain}
    \E\Opt_n(\om{p}) \geq \rho^s\E\,\abs{F}
    + \eta(1 - \rho)^{B/\eta}p^s\abs{\calC_n}.
\end{equation}
\end{lemma}

\begin{proof}[Proof of \Cref{lem:gain}]
We may assume that $\calC_n \neq \emptyset$, as otherwise the conclusion is trivial.
Couple \(\om{p}\) and \(\om{q}\) by \(\rho\)-thinning.
Condition on a realization $\om{q} = A$.
Since $\calW_n$ is hereditary, $F_A \cap \calC_n(\om{p})$ is feasible.
Each object in $F_A$ survives with probability $\rho^s$, so
\begin{equation*}
    \E\big[\abs{F_A \cap \calC_n(\om{p})} \mid \om{q} = A\big] = \rho^s\abs{F_A}.
\end{equation*}

For each $C \in \calC_n(A) \setminus F_A$, fix a set $T_C \subseteq A \setminus C$ attaining the minimum in the definition of $I_A(C)$.
If $C \subseteq \om{p}$ and $T_C \cap \om{p} = \emptyset$, then $C \subseteq \om{p} \subseteq A \setminus T_C$.
In this case, $C$ is free in $\om{p}$ because it is free in $A \setminus T_C$.
Thus, we may add all such objects to $F_A \cap \calC_n(\om{p})$ one at a time while preserving feasibility.

Since $C$ and $T_C$ are disjoint, we have
\begin{equation*}
    \Prob\bigl(C \subseteq \om{p},\ T_C \cap \om{p} = \emptyset \mid \om{q} = A\bigr) = \rho^s(1 - \rho)^{I_A(C)}.
\end{equation*}
By linearity of expectation,
\begin{equation*}
    \E\bigl[\Opt_n(\om{p}) \mid \om{q} = A\bigr] \geq \rho^s\abs{F_A} + \rho^s\sum_{C \in \calC_n(A) \setminus F_A}(1 - \rho)^{I_A(C)}.
\end{equation*}
Averaging over $A$ gives
\begin{equation}\label{eq:gain-before-jensen}
    \E\Opt_n(\om{p}) \geq \rho^s\E\,\abs{F}
    + \rho^s\E\Biggl[\,\sum_{C \in \calC_n(\om{q}) \setminus F}(1 - \rho)^{I_{\om{q}}(C)}\Biggr].
\end{equation}

To bound the second term, choose $\mathbf{C}$ uniformly at random from $\calC_n$, independently of $\om{q}$.
Let $\mathcal{E}$ be the event that $\mathbf{C} \in \calC_n(\om{q}) \setminus F$.
By our assumptions,
\begin{equation*}
    \Prob(\mathcal{E}) \geq \eta q^s,
    \qquad
    \Prob(\mathcal{E})\E\bigl[I_{\om{q}}(\mathbf{C}) \mid \mathcal{E}\bigr] \leq Bq^s,
\end{equation*}
so $\E[I_{\om{q}}(\mathbf{C}) \mid \mathcal{E}] \leq B/\eta$.
Since the function $x \mapsto (1 - \rho)^x$ is convex and decreasing, Jensen's inequality gives
\begin{equation*}
    \E\bigl[(1 - \rho)^{I_{\om{q}}(\mathbf{C})} \mid \mathcal{E}\bigr] \geq (1 - \rho)^{B/\eta}.
\end{equation*}
Hence,
\begin{align*}
    \E\Biggl[\,\sum_{C \in \calC_n(\om{q}) \setminus F}(1 - \rho)^{I_{\om{q}}(C)}\Biggr]
    &= \abs{\calC_n}\Prob(\mathcal{E})\E\bigl[(1 - \rho)^{I_{\om{q}}(\mathbf{C})} \mid \mathcal{E}\bigr] \\
    &\geq \eta q^s\abs{\calC_n}(1 - \rho)^{B/\eta}.
\end{align*}
Substituting this bound into~\eqref{eq:gain-before-jensen} and using $\rho q = p$ yields~\eqref{eq:gain}.
\end{proof}

In the proof of \Cref{thm:opt}, we apply \Cref{lem:gain} in two different ways.
To establish the \(0\)-statement (\Cref{clm:zero}), we start with the empty collection and exploit the fact that sufficiently strong thinning makes almost all surviving objects free in expectation.
This provides a large feasible collection which consists only with free objects.
To establish sharpness, we start with a largest feasible collection and show that even mild thinning near the threshold yields a substantial gain in expectation (\Cref{clm:gain}).

\begin{proof}[Proof of \Cref{thm:opt}]
The first condition in~\eqref{eq:bounds} and \Cref{lem:var} imply that, uniformly for $p = \Theta(p_0)$,
\begin{equation*}
    \Var\big(\Phi_a(\om{p})\big) \leq \Var\,\abs{\calC_n(\om{p})} = o(p^{2s}\abs{\calC_n}^2).
\end{equation*}
Then by Chebyshev's inequality, for every fixed $\gamma > 0$,
\begin{equation}\label{eq:concentration}
    \Prob\big(\abs{\Phi_a(\om{p}) - \E\Phi_a(\om{p})} \geq \gamma p^s\abs{\calC_n}\big)
    \leq \frac{\Var(\Phi_a(\om{p}))}{\gamma^2 p^{2s}\abs{\calC_n}^2} = o(1).
\end{equation}
We use this concentration throughout.

Fix $\cplus > 0$ as in the $1$-statement.
We first establish the corresponding $0$-statement using only the two conditions in~\eqref{eq:bounds}.

\begin{claim}\label{clm:zero}
    There exists $0 < \cminus < \cplus$ such that $\Prob(\om{\cminus p_0} \in \calA_n) \to 0$.
\end{claim}
\begin{claimproof}
Take $q = \cplus p_0$. By the second condition in~\eqref{eq:bounds}, there is a constant $B \geq 1$ such that
\begin{equation*}
    \E\Biggl[\,\sum_{C \in \calC_n(\om{q})} I_{\om{q}}(C)\Biggr] \leq Bq^s\abs{\calC_n}.
\end{equation*}
Let $F_A = \emptyset$ for every $A \subseteq \Omega_n$, which is feasible since $\calW_n$ is nonempty and hereditary.
Then
\begin{equation*}
    \E\,\abs{\calC_n(\om{q}) \setminus F} = \E\,\abs{\calC_n(\om{q})} = q^s\abs{\calC_n}.
\end{equation*}
For $\rho \in (0, 1)$, put $p = \rho q$.
Then \Cref{lem:gain} applies with $\eta = 1$ to give
\begin{equation*}
    \E\Opt_n(\om{p})
    \geq (1 - \rho)^B \E\,\abs{\calC_n(\om{p})}.
\end{equation*}
Choose a sufficiently small constant $\rho > 0$ such that $(1 - \rho)^B \geq (1 + a)/2$.
It follows that
\begin{equation*}
    \E\Phi_a(\om{p})
    = \E\Opt_n(\om{p}) - a \E\,\abs{\calC_n(\om{p})}
    \geq \frac{1 - a}{2}p^s\abs{\calC_n}.
\end{equation*}
We now take $\cminus = \rho \cplus$ so that $p = \rho q = \cminus p_0$. Since $\om{p} \in \calA_n$ if and only if $\Phi_a(\om{p}) < 0$, by choosing $\gamma = (1 - a)/2$ and applying \eqref{eq:concentration}, we have $\Prob(\om{\cminus p_0} \in \calA_n) \to 0$.
\end{claimproof}

Note that the probability
\begin{equation*}
    \Prob(\om{p} \in \calA_n)
    = \sum_{A \in \calA_n}p^{\abs{A}}(1 - p)^{\abs{\Omega_n} - \abs{A}}
\end{equation*}
is continuous in $p$. By \Cref{clm:zero} and the assumed $1$-statement, its values at $\cminus p_0$ and $\cplus p_0$ tend to zero and one, respectively. Then the intermediate value theorem provides $p_n^* \in [\cminus p_0, \cplus p_0]$ for all sufficiently large $n$ such that
\begin{equation}\label{eq:zero-median}
    \Prob\big(\Phi_a(\om{p_n^*}) < 0\big)
    = \Prob\big(\Phi_a(\om{p_n^*}) \geq 0\big)
    = \frac{1}{2}.
\end{equation}
For $0 < t \leq 1$, write
\begin{equation*}
    f(t) \coloneqq \frac{\E\Phi_a(\om{t})}{t^s\abs{\calC_n}}
    = \frac{\E\Opt_n(\om{t})}{t^s\abs{\calC_n}} - a.
\end{equation*}
For every fixed $\gamma > 0$, \eqref{eq:concentration} implies that, for all sufficiently large $n$, the random variable $\Phi_a(\om{p_n^*})/((p_n^*)^s\abs{\calC_n})$ lies in the interval $(f(p_n^*) - \gamma, f(p_n^*) + \gamma)$ with probability greater than $1/2$.
By~\eqref{eq:zero-median}, this interval must contain zero, so $\abs{f(p_n^*)} < \gamma$.
Since $\gamma > 0$ was arbitrary, it follows that
\begin{equation}\label{eq:small-window}
    f(p_n^*) = o(1).
\end{equation}
Although $\calA_n$ need not be monotone, the function $f$ is nonincreasing.
Indeed, for $0 < p < q \leq 1$, thinning $\om{q}$ to $\om{p}$ preserves feasibility and retains each object of a largest feasible collection with probability $(p/q)^s$.
Hence,
\begin{equation*}
    \E\Opt_n(\om{p}) \geq (p/q)^s\E\Opt_n(\om{q}),
\end{equation*}
which gives $f(p) \geq f(q)$.
To prove sharpness, we strengthen this inequality quantitatively near $p_n^*$.
Fix a constant $\ve \in (0, 1)$ and consider the two pairs
\begin{equation*}
    (p, q) = ((1 - \ve)p_n^*, p_n^*)
    \qquad\text{and}\qquad
    (p, q) = (p_n^*, (1 + \ve)p_n^*).
\end{equation*}
In the first case we thin from $p_n^*$, and in the second we thin to $p_n^*$.
For each pair, put $\rho = p/q$.

\begin{claim}\label{clm:gain}
    There exists $\delta > 0$ such that for both pairs and all sufficiently large $n$,
    \begin{equation*}
        f(p) \geq f(q) + \delta.
    \end{equation*}
\end{claim}
\begin{claimproof}
For each $A \subseteq \Omega_n$, fix $F_A \subseteq \calC_n(A)$ such that \(\abs{F_A}=\Opt_n(A)\) and write $F = F_{\om{q}}$.
We verify the hypotheses of \Cref{lem:gain} to apply it.
Set $\eta = (1 - a)/2$.
Since $q \geq p_n^*$ and $f$ is nonincreasing, \eqref{eq:small-window} gives $f(q) \leq f(p_n^*) \leq \eta$ for all sufficiently large $n$, whence
\begin{align*}
    \E\,\abs{\calC_n(\om{q}) \setminus F}
    &= q^s\abs{\calC_n} - \E\Opt_n(\om{q}) \\
    &= (1 - a - f(q))q^s\abs{\calC_n} \\
    &\ge \eta q^s\abs{\calC_n}.
\end{align*}
Since both choices of $q$ satisfy $q = \Theta(p_0)$, the second condition in~\eqref{eq:bounds} yields a common constant $B \geq 1$ such that
\begin{equation*}
    \E\Biggl[\,\sum_{C \in \calC_n(\om{q})} I_{\om{q}}(C)\Biggr] \leq Bq^s\abs{\calC_n}.
\end{equation*}
We may therefore apply \Cref{lem:gain}.
Since $\abs{F} = \Opt_n(\om{q})$, dividing~\eqref{eq:gain} by $p^s\abs{\calC_n} = \rho^s q^s\abs{\calC_n}$ and subtracting $a$ from both sides gives
\begin{equation*}
    f(p) \geq f(q) + \eta(1 - \rho)^{B/\eta}.
\end{equation*}
Since $1 - \rho \geq \ve/(1 + \ve)$ in both cases, the claim follows with $\delta = \eta\bigl(\frac{\ve}{1 + \ve}\bigr)^{B/\eta}$.
\end{claimproof}

For all sufficiently large $n$, \Cref{clm:gain} and~\eqref{eq:small-window} give
\begin{align*}
    f((1 - \ve)p_n^*) &\geq f(p_n^*) + \delta \geq \delta/2, \\
    f((1 + \ve)p_n^*) &\leq f(p_n^*) - \delta \leq -\delta/2.
\end{align*}
By~\eqref{eq:concentration} with $\gamma = \delta/2$, for each $p = (1 \pm \ve)p_n^*$, the random variable $\Phi_a(\om{p})$ has the same sign as $f(p)$ with high probability.
Since $\om{p} \in \calA_n$ if and only if $\Phi_a(\om{p}) < 0$, it follows that
\begin{equation*}
    \Prob(\om{(1 - \ve)p_n^*} \in \calA_n) \to 0,
    \qquad
    \Prob(\om{(1 + \ve)p_n^*} \in \calA_n) \to 1.
\end{equation*}
This completes the proof.
\end{proof}


\subsection{Schacht's transference theorem with sharp thresholds}\label{subsec:sharp}

Schacht's transference theorem supplies the $1$-statement required by \Cref{thm:opt}.
We show that $\bp$-balancedness gives both bounds in~\eqref{eq:bounds} and hence a sharp threshold at the same scale.

\begin{theorem}\label{thm:schacht+sharp}
    Fix an integer $k \geq 2$. Let $\HH = (\calH_n = (V_n, E_n))_{n \in \NN}$ be a sequence of $k$-uniform hypergraphs and let $\bp = (p_0(n))_{n \in \NN}$ be a sequence of probabilities with $p_0 \to 0$. Suppose that $\HH$ is $\den$-dense, $(K, \bp)$-bounded, and $\bp$-balanced for some $\den \geq 0$ and $K \geq 1$. Then for every fixed $a \in (\den, 1)$, the property
    \begin{equation*}
        V_{n, p} \to_a \calH_n
    \end{equation*}
    has a sharp threshold at scale $p_0$.
\end{theorem}

As in \Cref{ex:mantel}, we take vertices as objects and independent sets as feasible collections.
To make a vertex $v$ free, it suffices to isolate it by deleting one other vertex from each edge containing $v$.
Thus, the isolation cost of a vertex is at most its degree.

This bound explains the role of $\bp$-balancedness.
At $p = \Theta(p_0)$, the expected numbers of edges and vertices in $\calH_n[V_{n,p}]$ have the same order.
Since each hyperedge contributes \(k\) to the sum of the degrees, the isolation cost is \(O(1)\) on average.
When we thin the vertex set, vertices outside a largest independent set may become isolated and can then be added to its surviving part.
\Cref{lem:gain} uses the average bound on the isolation cost to quantify this gain in expectation.

\begin{proof}[Proof of \Cref{thm:schacht+sharp}]
Take $\Omega_n = \calC_n = V_n$ and let $\calW_n$ be the family of independent sets of $\calH_n$.
Since $k \geq 2$, the hereditary family $\calW_n$ contains every singleton, giving an optimization system of complexity $1$.
For every $A \subseteq V_n$, we have $\calC_n(A) = A$ and $\Opt_n(A) = \alpha(\calH_n[A])$, so $A \in \calA_n$ if and only if $A \to_a \calH_n$.

Write $X = V_{n,p}$. We verify~\eqref{eq:bounds} uniformly for $p = \Theta(p_0)$.
Since $p_0\abs{V_n} \to \infty$, we have
\begin{equation*}
    \Var\,\abs{X} = p(1-p)\abs{V_n} = o(p^2\abs{V_n}^2).
\end{equation*}
Bounding the isolation cost by the degree and using $\bp$-balancedness, we obtain
\begin{align*}
    \E\Biggl[\,\sum_{v \in X} I_X(v)\Biggr]
    &\leq \E\Biggl[\,\sum_{v \in X} \deg_{\calH_n[X]}(v)\Biggr] \\
    &= k\E e(\calH_n[X]) = kp^k\abs{E_n} = O(p\abs{V_n}).
\end{align*}

Finally, $\bp$-balancedness gives $p_0^k\abs{E_n} = \Theta(p_0\abs{V_n}) \to \infty$, so \Cref{thm:pre-sch} yields $\Prob(V_{n,Cp_0} \to_a \calH_n) \to 1$ for some constant $C \geq 1$.
The conclusion now follows from \Cref{thm:opt}.
\end{proof}


\section{Applications}\label{sec:applications}

In this section, we illustrate the scope of our sharp threshold criteria through several applications.
In \Cref{subsec:turan,subsec:hom}, we apply \Cref{thm:schacht+sharp} to relative Tur\'an problems and homothetic configurations by verifying the additional $\bp$-balancedness assumption.
In \Cref{subsec:csp,subsec:ramsey}, we apply \Cref{thm:opt} directly to problems beyond the scope of Schacht's transference theorem.
These include Max-CSPs and Max $q$-Cut, as well as Ramsey multiplicity, which illustrates the use of optimization systems of complexity greater than $1$.
Throughout this section, we count unlabelled copies of graphs and hypergraphs, so each copy of $F$ corresponds to $\abs{\Aut(F)}$ embeddings of $F$.


\subsection{Relative hypergraph Tur\'an properties}\label{subsec:turan}

Fix an integer \(r\ge2\).
For $r$-uniform hypergraphs $F$ and $G$, let
\begin{equation*}
    \ex(G, F) \coloneqq \max\{e(J) : J \subseteq G \text{ is } F\text{-free}\},
    \qquad
    \pi(F) \coloneqq \lim_{n \to \infty} \frac{\ex(K_n^{(r)}, F)}{\binom{n}{r}},
\end{equation*}
where $K_n^{(r)}$ denotes the complete $r$-uniform hypergraph on $[n]$.
We call $\pi(F)$ the \emph{Tur\'an density} of $F$.
Write $v(F)$ and $e(F)$ for the numbers of vertices and edges of $F$. Following Schacht~\cite{Schacht}, if $e(F) \geq 2$, define
\begin{equation*}
    m_r(F) \coloneqq \max\Biggl\{\frac{1}{r},\ \max_{\substack{F' \subseteq F\\ e(F') \geq 2}}\frac{e(F') - 1}{v(F') - r}\Biggr\},
\end{equation*}
and $m_r(F) \coloneqq 1/r$ if \(e(F)=1\).
We say that $F$ with $e(F) \geq 2$ is \emph{balanced} if
\begin{equation*}
    m_r(F) = \frac{e(F) - 1}{v(F) - r}.
\end{equation*}
We say that $F$ is \emph{strictly balanced} if, in addition, every proper subhypergraph $F' \subsetneq F$ with $e(F') \geq 2$ satisfies
\begin{equation*}
    \frac{e(F') - 1}{v(F') - r} < \frac{e(F) - 1}{v(F) - r}.
\end{equation*}
Write $G^{(r)}(n, p)$ for the binomial random $r$-uniform hypergraph.

Suppose that $F$ has a vertex contained in at least two edges, and fix $0 < \delta < 1 - \pi(F)$. By~\cite[Theorem~2.7]{Schacht}, there are constants $0 < c < C$, depending only on $F$ and $\delta$, such that for every sequence $p = p(n)$,
\begin{equation}\label{eq:turan-coarse}
    \Prob\big(\ex(G^{(r)}(n, p), F) < (\pi(F) + \delta)e(G^{(r)}(n, p))\big)
    \longrightarrow
    \begin{cases}
        0 & \text{if } p \leq cn^{-1/m_r(F)}, \\
        1 & \text{if } p \geq Cn^{-1/m_r(F)}.
    \end{cases}
\end{equation}
Indeed, Schacht's theorem is stated with a non-strict inequality in the property.
To obtain the strict inequality in the $1$-statement, we apply his theorem with $\delta/2$ in place of $\delta$.
Two intersecting edges of \(F\) span at most \(2r-1\) vertices, so \(m_r(F) \ge 1/(r-1) > 1/r\), which gives $p\binom{n}{r} \to \infty$, so that $G^{(r)}(n,p)$ has at least one edge with high probability.
Independently, Conlon and Gowers~\cite[Theorem~10.9]{Conlon-Gowers} proved the corresponding $1$-statement for strictly balanced forbidden hypergraphs.
The theorem below sharpens this transition for balanced forbidden hypergraphs.

\begin{theorem}\label{thm:turan}
    Let $F$ be a fixed balanced $r$-uniform hypergraph with a vertex contained in at least two edges. For every fixed $0 < \delta < 1 - \pi(F)$, the property
    \begin{equation*}
        \ex(G^{(r)}(n, p), F) < (\pi(F) + \delta)e(G^{(r)}(n, p))
    \end{equation*}
    has a sharp threshold at scale $n^{-1/m_r(F)}$.
\end{theorem}

We use the following lemma as a black box.
The density assertion follows from the supersaturation theorem of Erd\H{o}s and Simonovits~\cite[Theorem~1]{Erdos-Simonovits-Supersaturation}, and the boundedness assertion was proved by Schacht~\cite[Section~4.4, pp.~361--362]{Schacht}.

\begin{lemma}\label{lem:turan-bounded}
    For $F$ as in \Cref{thm:turan}, let $\HH = (\calH_n = (V_n, E_n))_{n \in \NN}$ be the sequence of $e(F)$-uniform hypergraphs with $V_n = E(K_n^{(r)})$ and $E_n$ the family of edge sets of copies of $F$ in $K_n^{(r)}$. Let $\bp = (p_0(n))_{n \in \NN}$ be given by $p_0(n) = n^{-1/m_r(F)}$. Then $\HH$ is $\pi(F)$-dense and $(K, \bp)$-bounded for some $K = K(F) \geq 1$.
\end{lemma}

\begin{proof}[Proof of \Cref{thm:turan}]
Set $k = e(F) \geq 2$ and $a = \pi(F) + \delta \in (0, 1)$. Take $\HH$, $\bp$, and \(K\) as in \Cref{lem:turan-bounded} so that $\HH$ is $\pi(F)$-dense and $(K, \bp)$-bounded.

For $X \subseteq V_n$, let $G_X$ be the $r$-uniform hypergraph on $[n]$ with edge set $X$.
The independent sets in $\calH_n[X]$ are precisely the edge sets of $F$-free subhypergraphs of $G_X$.
Consequently,
\begin{equation*}
    X \to_a \calH_n \quad\Longleftrightarrow\quad \ex(G_X, F) < a\, e(G_X).
\end{equation*}
Since $G_{V_{n, p}}$ has distribution $G^{(r)}(n, p)$, the property in~\eqref{eq:turan-coarse} is precisely $V_{n, p} \to_a \calH_n$.

Since $p_0 \to 0$, it remains to verify that $\HH$ is $\bp$-balanced in order to apply \Cref{thm:schacht+sharp}.
As $F$ is balanced, it has no isolated vertices, since deleting one would increase the ratio $(e(F)-1)/(v(F)-r)$.
Thus, each edge of $\calH_n$ corresponds to exactly $\abs{\Aut(F)}$ injections from $V(F)$ to $[n]$, and hence
\begin{equation*}
    \abs{V_n} = \binom{n}{r} = \Theta(n^r), \qquad
    \abs{E_n} = \frac{(n)_{v(F)}}{\abs{\Aut(F)}} = \Theta_F(n^{v(F)}).
\end{equation*}
By the balancedness of $F$, we obtain
\begin{equation*}
    p_0^{k - 1}\abs{E_n} = \Theta_F\Bigl(n^{v(F) - (e(F) - 1)/m_r(F)}\Bigr) = \Theta_F(n^r) = \Theta_F(\abs{V_n}).
\end{equation*}
Moreover, since $F$ contains two intersecting edges, we have $m_r(F) > 1/r$, whence
\begin{equation*}
    p_0\abs{V_n} = \Theta(n^{r - 1/m_r(F)}) \longrightarrow \infty.
\end{equation*}
Hence \Cref{thm:schacht+sharp} applies with $\den = \pi(F)$, yielding the required sharp threshold.
\end{proof}


\subsection{Homothetic configurations, arithmetic progressions, and corners}\label{subsec:hom}

Fix an integer $r \geq 1$ and a finite set $F \subseteq \NN^r$ with $k = \abs{F} \geq 3$. A \emph{homothetic copy of $F$} is a set $y + \lambda F$, where $y \in \mathbb{Z}^r$ and $\lambda \in \mathbb{Z}_{>0}$. For $X \subseteq [n]^r$, write $X \to_\delta F$ if every $Y \subseteq X$ with $\abs{Y} \geq \delta\abs{X}$ contains such a copy.

In its finite form, the multidimensional Szemer\'edi theorem of Furstenberg and Katznelson~\cite[Theorem~B]{Furstenberg-Katznelson} states that for every fixed $\delta > 0$, we have $[n]^r \to_\delta F$ for all sufficiently large $n$ (see also~\cite[Theorem~10.3]{Gowers2007}).
Special cases include Szemer\'edi's theorem on arithmetic progressions~\cite{Szemeredi} and the corners theorem of Ajtai and Szemer\'edi~\cite[Theorem~2]{Ajtai-Szemeredi}.
A natural question is how small $p$ can be while $([n]^r)_p \to_\delta F$ still holds with high probability.

For every fixed $\delta \in (0, 1)$, the proof of~\cite[Theorem~2.3]{Schacht} gives constants $0 < c < C$, depending only on $F$ and $\delta$, such that for every sequence $p = p(n)$,
\begin{equation}\label{eq:hom-coarse}
    \mathbb{P}\big(([n]^r)_p \to_\delta F\big)
    \longrightarrow
    \begin{cases}
        0 & \text{if } p \leq cn^{-1/(k - 1)}, \\
        1 & \text{if } p \geq Cn^{-1/(k - 1)}.
    \end{cases}
\end{equation}
Conlon and Gowers~\cite[Theorem~10.4]{Conlon-Gowers} independently proved the corresponding $1$-statement in the cyclic setting.
We sharpen the transition as follows.

\begin{theorem}\label{thm:hom}
    For $r$ and $F$ as above and every $\delta \in (0, 1)$, the property $([n]^r)_p \to_\delta F$ has a sharp threshold at scale $n^{-1/(k - 1)}$.
\end{theorem}

The following lemma follows from the proof of the $1$-statement of~\cite[Theorem~2.3, Section~4.1, pp.~354--355]{Schacht}, with a minor adjustment to account for our definition of homothetic copies.

\begin{lemma}\label{lem:hom-bounded}
    For $r$, $F$, and $k$ as above, let $\HH = (\calH_n = (V_n, E_n))_{n \in \NN}$ be the sequence of $k$-uniform hypergraphs with $V_n = [n]^r$ and $E_n$ the family of homothetic copies of $F$ in $[n]^r$.
    Let $\bp = (p_0(n))_{n \in \NN}$ be given by $p_0(n) = n^{-1/(k - 1)}$.
    Then $\abs{E_n} = \Theta_F(n^{r + 1})$, and $\HH$ is $0$-dense and $(K, \bp)$-bounded for some $K = K(F) \geq 1$.
\end{lemma}

Schacht's definition of a homothetic copy~\cite[p.~336]{Schacht} requires $\lambda > 0$ but does not explicitly require $\lambda$ to be an integer.
For some configurations $F$, a nonintegral dilation can still map every point of $F$ to a lattice point.
To ensure that the dilation factor is an integer, we apply Schacht's density estimate to a configuration $F'$ obtained by adding two adjacent lattice points to $F$.
Indeed, the images of these two points differ by $\lambda$ in one coordinate, so $\lambda$ must be an integer.
Moreover, distinct homothetic copies of $F'$ restrict to distinct homothetic copies of $F$, since the diameter and the coordinate minima of a copy of $F$ uniquely determine the dilation and the translation.
Thus, the same lower bound on the number of copies holds for $F$.

For the boundedness assertion, the proof of~\cite[(32)]{Schacht} applies verbatim, since each point lies in $O_F(n)$ copies and each pair of distinct points lies in $O_F(1)$ copies.

\begin{proof}[Proof of \Cref{thm:hom}]
Take $\HH$, $\bp$, and \(K\) as in \Cref{lem:hom-bounded} so that $\HH$ is $0$-dense and $(K, \bp)$-bounded.
Then $X \to_\delta \calH_n$ if and only if $X \to_\delta F$, so the property in~\eqref{eq:hom-coarse} is precisely $V_{n, p} \to_\delta \calH_n$.

Since $p_0 \to 0$, it remains to verify that $\HH$ is $\bp$-balanced.
Since $\abs{V_n} = n^r$ and $\abs{E_n} = \Theta_F(n^{r + 1})$ by \Cref{lem:hom-bounded}, we have
\begin{equation*}
    p_0^{k - 1}\abs{E_n} = \Theta_F(n^r) = \Theta_F(\abs{V_n}), \qquad
    p_0\abs{V_n} = n^{r - 1/(k - 1)} \longrightarrow \infty,
\end{equation*}
where the last limit uses $r \geq 1$ and $k \geq 3$. Thus, $\HH$ is $\bp$-balanced, and $p_0 \to 0$. Then
\Cref{thm:schacht+sharp} applies with $\den = 0$ and $a = \delta$ to yield the conclusion.
\end{proof}

We obtain the following two immediate corollaries of \Cref{thm:hom}.
For the first, take $r = 1$ and $F = [k]$, and for the second, take $r = 2$ and $F = \{(1, 1), (2, 1), (1, 2)\}$.

\begin{corollary}[Arithmetic progressions]\label{cor:ap}
    For every $k \geq 3$ and $\delta \in (0, 1)$, the property that every subset of $[n]_p$ of size at least $\delta\abs{[n]_p}$ contains a nontrivial $k$-term arithmetic progression has a sharp threshold at scale $n^{-1/(k - 1)}$.
\end{corollary}

\begin{corollary}[Corners]\label{cor:corners}
    For every $\delta \in (0, 1)$, the property that every $Y \subseteq ([n]^2)_p$ with $\abs{Y} \geq \delta\abs{([n]^2)_p}$ contains a corner
    \begin{equation*}
        \{(x, y),\, (x + d, y),\, (x, y + d)\}\qquad (d \in \mathbb{Z}_{>0}),
    \end{equation*}
    has a sharp threshold at scale $n^{-1/2}$.
\end{corollary}


\subsection{Max-CSPs and Max \texorpdfstring{$q$}{q}-Cut}\label{subsec:csp}

Fix an integer $q \geq 2$.
A graph is $q$-colorable if its vertices can be partitioned into $q$ independent sets, some of which may be empty.
We are interested in the minimum number of edges that must be deleted from a graph to make it $q$-colorable.

For a graph $G$ on $[n]$, let $\MaxCut_q(G)$ denote the maximum number of edges joining distinct classes of a partition $[n] = V_1 \cup \cdots \cup V_q$, where the classes may be empty.
The minimum number of edges whose deletion makes $G$ $q$-colorable is therefore $e(G) - \MaxCut_q(G)$.
For a fixed $0 < t < 1/q$, we ask when every $q$-coloring of the vertices of $G(n,p)$ leaves more than a $t$-fraction of its edges monochromatic.

We can express the Max $q$-Cut problem in terms of constraints.
Associate with each vertex $i$ a variable $x_i$ taking values in $[q]$ and with each edge $ij$ the constraint $x_i \neq x_j$.
Then $\MaxCut_q(G)$ is precisely the maximum number of constraints that can be simultaneously satisfied by a single assignment $[n] \to [q]$.

More generally, fix a finite set $D$ and an integer $k \geq 2$, and let $x_1, \ldots, x_n$ be variables taking values in $D$.
A \emph{constraint} of arity $k$ consists of an ordered $k$-tuple of distinct variables $(x_{i_1}, \ldots, x_{i_k})$ and a nonempty relation $R \subseteq D^k$, where we assume $i_1 < \cdots < i_k$.
An assignment $\sigma \colon [n] \to D$ \emph{satisfies} this constraint if
\begin{equation*}
    (\sigma(i_1), \ldots, \sigma(i_k)) \in R.
\end{equation*}
A collection of constraints on a given set of variables is called an \emph{instance} of a \emph{constraint satisfaction problem} (CSP).
A CSP is called a \emph{$k$-CSP} if every constraint has arity $k$.
An instance is \emph{satisfiable} if there exists an assignment satisfying all its constraints.
The corresponding optimization problem, called Max-CSP, asks for the maximum number of constraints that can be simultaneously satisfied.
Both CSP and Max-CSP are fundamental problems in theoretical computer science.
For a recent survey on random CSPs, see Sun~\cite{Sun2026}.

Here we consider only \emph{simple} and \emph{unweighted} instances.
An instance is simple if no constraint is repeated, although distinct relations may be imposed on the same $k$-set of variables.
We thus identify each instance with its set of constraints.
In an unweighted instance, the value of an assignment is the number of constraints it satisfies.

For each $n \in \NN$, let $\Omega_n$ be a $k$-CSP instance on $x_1, \ldots, x_n$ over $D$.
For $A \subseteq \Omega_n$, we denote by $\Opt_n(A)$ the maximum number of constraints in $A$ that can be simultaneously satisfied by a single assignment $[n] \to D$.
For Max $q$-Cut, we take $D = [q]$, $k = 2$, and $\Omega_n = E(K_n)$ under the identification above.
Then for every graph $G$ on $[n]$, we have
\begin{equation*}
    \Opt_n(E(G)) = \MaxCut_q(G).
\end{equation*}

Let $\om{p}$ be the random instance obtained by retaining each constraint in $\Omega_n$ independently with probability $p$.
A natural question is how small $p$ can be while the maximum proportion of simultaneously satisfiable constraints remains close to that of the original instance.
The following result of Bennett, Reichman, and Shinkar~\cite[Lemma~4.1(2)]{Bennett-Reichman-Shinkar} addresses this question.

\begin{lemma}\label{lem:csp-percolation}
    Let $(\Omega_n)_{n \in \NN}$ be a sequence of simple unweighted $k$-CSP instances over a fixed finite set $D$, where $\Omega_n$ is a set of constraints on $x_1, \dots, x_n$.
    Suppose that $\Opt_n(\Omega_n) < \abs{\Omega_n}$ for all sufficiently large $n$.
    Then there exists a constant $K > 0$ depending only on $\abs{D}$ such that for every fixed $\ve \in (0, 1)$, if
    \begin{equation*}
        p > \frac{Kn}{\ve^2\abs{\Omega_n}},
    \end{equation*}
    then with high probability $\om{p} \neq \emptyset$ and
    \begin{equation*}
        \abs*{\frac{\Opt_n(\om{p})}{\abs{\om{p}}} - \frac{\Opt_n(\Omega_n)}{\abs{\Omega_n}}} < \ve.
    \end{equation*}
\end{lemma}

When $\abs{\Omega_n} = \Theta(n^k)$, \Cref{lem:csp-percolation} shows that retaining a linear number of constraints in expectation suffices to preserve the optimum proportion up to any fixed additive error.
In particular, if the optimum proportion in $\Omega_n$ stays below $a$ by a fixed positive amount, then $\Opt_n(\om{p}) < a\abs{\om{p}}$ with high probability whenever $p \geq Cn^{1-k}$ for a sufficiently large constant $C$.
This gives the $1$-statement at scale $n^{1-k}$.
We show that the corresponding threshold is sharp.

\begin{theorem}\label{thm:csp}
    Fix a finite set $D$ and an integer $k \geq 2$. Let $(\Omega_n)_{n \in \NN}$ be a sequence of simple unweighted $k$-CSP instances over $D$ as above. Suppose that $\abs{\Omega_n} = \Theta(n^k)$ and that for some $a \in (0, 1)$,
    \begin{equation*}
        \limsup_{n \to \infty} \frac{\Opt_n(\Omega_n)}{\abs{\Omega_n}} < a.
    \end{equation*}
    Then the property
    \begin{equation*}
        \Opt_n(\om{p}) < a\abs{\om{p}}
    \end{equation*}
    has a sharp threshold at scale $n^{1 - k}$.
\end{theorem}

To see the obstruction to using Schacht's framework, consider Max $2$-Cut with $\Omega_n = E(K_n)$.
Let $\calH_n$ be a hypergraph on $\Omega_n$ whose independent sets are precisely the feasible sets.
For every odd cycle $C$ in $K_n$, the set $E(C)$ is not independent in $\calH_n$, whereas every proper subset of $E(C)$ is independent.
Thus, $E(C)$ must itself be a hyperedge of $\calH_n$.
Consequently, the sizes of the hyperedges cannot be bounded independently of $n$.

\begin{proof}[Proof of \Cref{thm:csp}]
We apply \Cref{thm:opt} with $\calC_n = \Omega_n$ and $\calW_n$ the family of all satisfiable subsets of $\Omega_n$.
Clearly, $\calW_n$ is hereditary and contains every singleton, since each constraint involves distinct variables and is specified by a nonempty relation.
Thus, we obtain an optimization system of complexity $1$ such that for every $A \subseteq \Omega_n$,
\begin{equation*}
    \Phi_a(A) = \Opt_n(A) - a\abs{A}.
\end{equation*}

Set $p_0 = n^{1-k}$, so that $p_0 \to 0$.
By assumption, there exists $\ve \in (0,1)$ such that $\Opt_n(\Omega_n) \leq (a-\ve)\abs{\Omega_n}$ for all sufficiently large $n$.
Since $n/\abs{\Omega_n} = \Theta(p_0)$, \Cref{lem:csp-percolation} implies that
\begin{equation*}
    \Prob\bigl(\Phi_a(\om{\cplus p_0}) < 0\bigr) \longrightarrow 1
\end{equation*}
for some constant $\cplus > 0$.

It remains to verify the two bounds in~\eqref{eq:bounds}.
Let $p = \Theta(p_0)$.
Since $p\abs{\Omega_n} = \Theta(n)$, we have
\begin{equation*}
    \Var\,\abs{\calC_n(\om{p})} = \Var\,\abs{\om{p}} = p(1-p)\abs{\Omega_n} = o(p^2\abs{\calC_n}^2),
\end{equation*}
which gives the first bound.

For the second bound, fix $A \subseteq \Omega_n$ and $C \in A$.
To make $C$ free in $A$, it suffices to delete all other constraints in $A$ that share a variable with $C$.
Indeed, we may then reassign the variables of $C$ to satisfy it without affecting any other remaining constraint.
Consequently, the sum of the isolation costs in $A$ is bounded by the number of ordered pairs of distinct constraints in $A$ sharing a variable.

Once the $k$ variables are fixed, a constraint is uniquely determined by a nonempty relation $R \subseteq D^k$.
Since $\Omega_n$ is simple and $D$ and $k$ are fixed, there are only $O(1)$ constraints on each $k$-set of variables.
Thus, each constraint shares a variable with $O(n^{k-1})$ other constraints.
Since any two distinct constraints are both retained with probability $p^2$, we obtain
\begin{equation*}
    \E\Biggl[\,\sum_{C \in \om{p}} I_{\om{p}}(C)\Biggr]
    = O\bigl(p^2\abs{\Omega_n}n^{k-1}\bigr)
    = O(p\abs{\calC_n}),
\end{equation*}
where the last equality follows from $pn^{k-1} = \Theta(1)$.
This verifies the second bound and completes the proof by \Cref{thm:opt}.
\end{proof}

We now return to Max $q$-Cut, whose asymptotic behavior in sparse random graphs has been studied in~\cite{CGHS,Bayati-Gamarnik-Tetali}.
The following is an immediate consequence of \Cref{thm:csp}.

\begin{corollary}[Max $q$-Cut]\label{cor:cut}
    Let $q \geq 2$ be a fixed integer and let $0 < t < 1/q$. For $G = G(n, p)$, the property
    \begin{equation*}
        \MaxCut_q(G) < (1 - t)e(G)
    \end{equation*}
    has a sharp threshold at scale $n^{-1}$.
\end{corollary}

\begin{proof}[Proof of Corollary~\ref{cor:cut}]
For $\Omega_n = E(K_n)$, we have $\abs{\Omega_n} = \binom{n}{2} = \Theta(n^2)$, and $\om{p}$ is the edge set of $G(n,p)$.
Hence, to apply \Cref{thm:csp} with $a = 1 - t$, it suffices to show that
\begin{equation*}
    \limsup_{n \to \infty} \frac{\MaxCut_q(K_n)}{\binom{n}{2}} < 1 - t.
\end{equation*}

For each partition $[n] = V_1 \cup \cdots \cup V_q$, we have
\begin{equation*}
    \sum_{1 \leq i < j \leq q} \abs{V_i}\abs{V_j}
    = \frac{1}{2}\Biggl(n^2 - \sum_{i=1}^q \abs{V_i}^2\Biggr)
    \leq \biggl(1 - \frac{1}{q}\biggr)\frac{n^2}{2}.
\end{equation*}
Thus, we obtain
\begin{equation*}
    \frac{\MaxCut_q(K_n)}{\binom{n}{2}}
    \leq \biggl(1 - \frac{1}{q}\biggr)\frac{n}{n - 1},
\end{equation*}
which implies
\begin{equation*}
    \limsup_{n \to \infty} \frac{\MaxCut_q(K_n)}{\binom{n}{2}} \leq 1 - \frac{1}{q} < 1 - t.
\end{equation*}
\Cref{thm:csp} now yields a sharp threshold at scale $n^{1 - 2} = n^{-1}$.
\end{proof}


\subsection{Graph Ramsey multiplicity}\label{subsec:ramsey}

Fix a graph $H$ with at least two edges and an integer $\ell \geq 2$.
Ramsey's theorem asserts that every $\ell$-edge-coloring of $K_n$ contains a monochromatic copy of $H$ for all sufficiently large $n$.
A natural quantitative question is how many monochromatic copies of $H$ every such coloring must contain.
A simple averaging argument already gives a lower bound of order $n^{v(H)}$.
The Ramsey multiplicity problem asks for the largest proportion of monochromatic copies of $H$ that can be guaranteed asymptotically.

For a graph $G$, let $N_H(G)$ denote the number of copies of $H$ in $G$ and let $\Mono_{H, \ell}(G)$ denote the minimum number of monochromatic copies of $H$ over all $\ell$-edge-colorings of $G$.
We define the \emph{$\ell$-color Ramsey multiplicity constant} of $H$ by
\begin{equation*}
    c^{\mathrm{Ram}}_{H, \ell} \coloneqq \lim_{n \to \infty} \frac{\Mono_{H, \ell}(K_n)}{N_H(K_n)}.
\end{equation*}
It is well known that the above limit exists and satisfies
\begin{equation*}
    0 < c^{\mathrm{Ram}}_{H, \ell} \leq \ell^{1-e(H)} < 1.
\end{equation*}
See, for instance, Fox and Wigderson~\cite[Sections~1.1 and~1.3]{Fox-Wigderson}.

The upper bound follows by coloring each edge independently and uniformly at random.
A classical question in Ramsey multiplicity asks when this bound is tight.
In 1959, Goodman~\cite{Goodman} showed that $c^{\mathrm{Ram}}_{K_3,2} = 1/4$.
Motivated by this, Erd\H{o}s conjectured that the upper bound is tight for every clique when $\ell = 2$.
However, Thomason~\cite{Thomason} disproved this conjecture for every $K_k$ with $k \geq 4$.

Here, we are interested in how much of the Ramsey multiplicity guaranteed in the complete graph persists in a sparse random graph.
Given $0 < t < c^{\mathrm{Ram}}_{H, \ell}$, we ask how large $p$ must be for $G(n, p)$ to satisfy
\begin{equation*}
    \Mono_{H, \ell}(G(n, p)) > tN_H(G(n, p))
\end{equation*}
with high probability.
For every graph $H$ with $m_2(H) > 1$, the $0$-statement at scale $n^{-1/m_2(H)}$ follows from the random Ramsey theorem of R\"odl and Ruci\'nski~\cite{Rodl-Rucinski}.
For the corresponding $1$-statement, we use the following special case of a recent result of Allen, B\"ottcher, Lada, and Mergoni Cecchelli~\cite[Theorem~1.8]{ABLM}.

\begin{lemma}\label{lem:ramsey-multiplicity}
    Let $H$ and $\ell$ be as in \Cref{thm:ramsey}. For every $0 < \ve < c^{\mathrm{Ram}}_{H, \ell}$, there exists a constant $C > 0$ such that if $p \geq Cn^{-1/m_2(H)}$, then with high probability
    \begin{equation*}
        \Mono_{H, \ell}(G(n, p)) \geq (c^{\mathrm{Ram}}_{H, \ell} - \ve)p^{e(H)}N_H(K_n).
    \end{equation*}
\end{lemma}

Using \Cref{thm:opt,lem:ramsey-multiplicity}, we establish sharp thresholds for Ramsey multiplicity problems.

\begin{theorem}\label{thm:ramsey}
    Let $H$ be a fixed $2$-balanced graph with $m_2(H) > 1$ and let $\ell \geq 2$ be a fixed integer. For every $0 < t < c^{\mathrm{Ram}}_{H, \ell}$, the property
    \begin{equation*}
        \Mono_{H, \ell}(G(n, p)) > tN_H(G(n, p))
    \end{equation*}
    has a sharp threshold at scale $n^{-1/m_2(H)}$.
\end{theorem}

While the lower bound in \Cref{lem:ramsey-multiplicity} is expressed in terms of the expected number of copies of $H$, we use the actual number of copies in \Cref{thm:ramsey}.
This ensures that the property does not depend on $p$, as required by \Cref{thm:opt}.

\begin{proof}[Proof of \Cref{thm:ramsey}]
Let $p_0 = n^{-1/m_2(H)}$.
Take $\Omega_n = E(K_n)$ and let $\calC_n$ consist of the edge sets of copies of $H$ in $K_n$.
Since $H$ is $2$-balanced, it has no isolated vertices, so each copy is determined by its edge set.
Let $\calW_n$ consist of all $F \subseteq \calC_n$ for which some $\ell$-edge-coloring of $K_n$ makes every copy in $F$ nonmonochromatic.
This family is hereditary and contains every singleton since $e(H), \ell \geq 2$.
These form an optimization system of complexity \(e(H)\).
Since every $\ell$-edge-coloring of a graph $G$ on $[n]$ extends to $K_n$, $\Opt_n(E(G))$ is the maximum number of nonmonochromatic copies of $H$ over all $\ell$-edge-colorings of $G$.
Hence
\begin{equation*}
    \abs{\calC_n(E(G))} = N_H(G), \qquad
    \Opt_n(E(G)) = N_H(G) - \Mono_{H,\ell}(G).
\end{equation*}
Taking $a = 1-t$, we obtain $\Phi_a(E(G)) = tN_H(G) - \Mono_{H,\ell}(G)$, so $\Phi_{1-t}(E(G)) < 0$ is precisely the desired property.

Both bounds in~\eqref{eq:bounds} follow by counting pairs of copies sharing an edge.
For $A \subseteq \Omega_n$, let $D(A)$ count the ordered pairs $(C,C')$ in $\calC_n(A)^2$ with $C \cap C' \neq \emptyset$, including pairs with $C = C'$.
Since edge-disjoint copies appear independently, we have
\begin{align*}
    \Var\,\abs{\calC_n(\om{p})}
    &= \sum_{C,C' \in \calC_n}
    \bigl(p^{\abs{C \cup C'}} - p^{2e(H)}\bigr) \\
    &\leq \sum_{\substack{C,C' \in \calC_n \\ C \cap C' \neq \emptyset}}
    p^{\abs{C \cup C'}}
    = \E D(\om{p}).
\end{align*}
Also, for each $C \in \calC_n(A)$, if we delete one edge of $C' \setminus C$ for every other copy $C'$ in $\calC_n(A)$ sharing an edge with $C$, we can recolor $C$ to make it nonmonochromatic without affecting any other remaining copy.
This makes $C$ free, so $\sum_{C \in \calC_n(A)} I_A(C) \leq D(A)$.

Let $p = \Theta(p_0)$ and fix $C \in \calC_n$.
Condition on the event that $C \subseteq \om{p}$.
For each nonempty $J \subseteq C$, write $v(J)$ for the number of endpoints of the edges in $J$.
There are $O_H(n^{v(H)-v(J)})$ copies $C'$ with $C \cap C' = J$, each present with conditional probability $p^{e(H)-\abs{J}}$.
By $2$-balancedness, $e(H)-1 = m_2(H)(v(H)-2)$ and $\abs{J}-1 \leq m_2(H)(v(J)-2)$, so
\begin{equation*}
    n^{v(H)-v(J)}p^{e(H)-\abs{J}}
    = \Theta\bigl(n^{2-v(J)+(\abs{J}-1)/m_2(H)}\bigr) = O(1).
\end{equation*}
Summing over the $O_H(1)$ choices of $J$, we see that, conditional on $C \subseteq \om{p}$, the expected number of copies in $\calC_n(\om{p})$ sharing an edge with $C$ is $O(1)$.
Since each $C \in \calC_n$ is present with probability $p^{e(H)}$, we obtain
\begin{equation*}
    \E D(\om{p}) = O\bigl(p^{e(H)}\abs{\calC_n}\bigr) = O(\mu),
\end{equation*}
where
\begin{equation*}
    \mu \coloneqq p^{e(H)}\abs{\calC_n}
    = p^{e(H)}N_H(K_n)
    = \Theta(n^2p) \longrightarrow \infty.
\end{equation*}
Thus, the variance is $O(\mu) = o(\mu^2)$ and the expected total isolation cost is $O(\mu)$, verifying both bounds in~\eqref{eq:bounds}.

Finally, choose $t < b < c^{\mathrm{Ram}}_{H,\ell}$ and let $C$ be the constant given by \Cref{lem:ramsey-multiplicity} with $\ve = c^{\mathrm{Ram}}_{H,\ell} - b$.
Set $p = Cp_0$ and let $G = G(n,p)$.
Identifying $E(G)$ with $\om{p}$, we have $\E N_H(G) = \E\,\abs{\calC_n(E(G))} = \mu$.
The variance bound above and Chebyshev's inequality give $N_H(G) = (1+o(1))\mu$ with high probability.
Since $b > t$, it follows from \Cref{lem:ramsey-multiplicity} that with high probability
\begin{equation*}
    \Mono_{H,\ell}(G) \geq b\mu > tN_H(G).
\end{equation*}
This proves the required $1$-statement, hence \Cref{thm:opt} applies with $a = 1-t$.
\end{proof}


\subsection*{Acknowledgements}
This project was initiated during the first author's visit to Yonsei University. He thanks Yonsei University for its hospitality and for providing a wonderful working environment.


\subsection*{Statement of AI use}
The authors began with the idea of using almost monotonicity~\cite{KLLM,Lifshitz} for years, which worked out with help of GPT-5.6. During the polishing process, GPT-6 observed that the second moment argument suffices, which turned into the current proof after further simplification by the authors. The authors also used GPT-6.3 Astra and Claude Opus 5.5 to polish the presentation. The authors reviewed all revisions and take full responsibility for the content of the paper.


\providecommand{\MR}[1]{}
\providecommand{\MRhref}[2]{%
    \href{http://www.ams.org/mathscinet-getitem?mr=#1}{#2}%
}

\bibliographystyle{amsplain_initials_nobysame}
\bibliography{bibfile}


\end{document}